\documentclass[a4paper]{amsart}
\usepackage[utf8]{inputenc}
\usepackage{ae,aecompl,amsbsy,amssymb,amsmath,amsthm,
eurosym,amsfonts,epsfig,graphicx,graphics,verbatim,enumerate,esint,color,MnSymbol}
\usepackage{enumitem,enumerate}
\usepackage{comment}

\theoremstyle{plain}
\newtheorem{theorem}{Theorem}[section]

\newtheorem{lemma}[theorem]{Lemma}
\newtheorem{proposition}[theorem]{Proposition}
\newtheorem{corollary}[theorem]{Corollary}

\theoremstyle{definition}
\newtheorem{definition}[theorem]{Definition}

\theoremstyle{remark}
\newtheorem{remark}[theorem]{Remark}

\allowdisplaybreaks

\usepackage{todonotes}
\usepackage{hyperref}
\hypersetup{colorlinks=true,linkcolor=blue}

\usepackage{cleveref}
\numberwithin{equation}{section}

\title{Compactness of operators via weak-integral representations}
\date{\today}

\author{Timo S. H\"anninen}
\address{Timo S. H\"anninen, Mathematics Research Centre, Tampere University, Finland}
\email{timo.s.hanninen@tuni.fi}

\author{Tuomas Oikari}
\address{Tuomas Oikari, Aalto University, Department of Mathematics and Systems Analysis, P.O. Box 11100,
	FI-00076 Aalto, Finland}
\email{tuomas.oikari@aalto.fi}

\begin{document}

\begin{abstract}
	We prove that weak integration preserves complete continuity of operators. Since complete continuity is equivalent to compactness on reflexive (and various other) spaces, this reduces sufficient criteria for compactness of operators to that of their model operators. 

We illustrate this principle in the case of the dyadic representation theorem for Calder\'on--Zygmund operators by
completing the characterization of the compactness of commutators 
of Calder\'on--Zygmund operators and pointwise multiplications in the Bloom two-weight setting.
\end{abstract}

\maketitle

\section{Introduction}
The purpose of this paper is to describe \emph{the principle of compactness of operators via weak-integral representations}. This allows to reduce the compactness of operators (complicated) to the compactness of their model operators (simple). We illustrate this principle within harmonic analysis by proving that the commutator $[b,T]$ of a non-degenerate Calder\'on--Zygmund operator $T$ and a pointwise multiplier $b$ is compact from $L^p(\mu)$ to $L^q(\lambda)$ in the regime $p>q$ in the presence of Muckenhoupt weights $\mu\in A_p$ and $\lambda \in A_q$ if and only if it is bounded.

\begin{definition}[Weak-integral representation]

We say that a linear operator $T:X\to Y$ from a Banach space $X$ to another Banach space $Y$ has a {\it weak-integral representation} in terms of a family $\{S_\omega:X\to Y\}_{\omega \in \Omega}$ of operators indexed by a measure space $(\Omega, \mu)$ if  for some dense set $X_0$ of $X$ and some norming set $Y_0^*$ of $Y^*$ we have 
$$
\langle Tx,y^*\rangle=\int_\Omega \langle S_\omega x,y^*\rangle \,\mathrm{d}\mu(\omega)\quad\text{for every $x\in X_0$ and $y^*\in Y_0^*$}.
$$ We assume the integrand $\omega\mapsto \langle S_\omega x,y^*\rangle $ to be integrable for every $x\in X_0$ and $y^*\in Y_0^*$.   
\end{definition}Such representations are widely used in analysis and can be used to study the operator $T$ by means of the operators $S_\omega$. For instance, Petermichl \cite{petermichl_dyadic_2000} represented the Hilbert transform as an average of dyadic shifts, and Hyt\"onen \cite{hytonen_sharp_2012} extended this to all Calder\'on--Zygmund operators, with dyadic shifts and paraproducts as the model operators. 

Often the point is that various properties of operators are preserved by (weak) averaging and that the model operators $S_\omega$ are typically much simpler than the original operator $T$.
In particular, operator norm bounds are preserved by averaging, as essentially captured by the following estimate,
\begin{equation}
\begin{split}
    \label{eq:simple_argument}
&\lVert T \rVert=| \sup_{y^*\in B_{Y^*}} \sup_{x \in B_X} \int_\Omega \langle S_\omega x,y^*\rangle \mathrm{d}\mu|\\
&\leq  \int_\Omega  \sup_{y^*\in B_{Y^*}} \sup_{x \in B_X} |\langle S_\omega x,y^*\rangle| \mathrm{d}\mu=\int_\Omega \lVert S_\omega \rVert\mathrm{d}\mu.
\end{split}
\end{equation}
While it is immediate that bounds are inherited, the inheritance of compactness is less obvious. It turns out that the argument \eqref{eq:simple_argument} can be refined. Combined with the fact that a linear operator in a reflexive space is completely continuous if and only if it is compact, that leads to the following principle:

\begin{theorem}[Complete continuity and compactness via weak-integral representation]\label{thm:bilReprCCont-intro}Let $T:X\to Y$ be a bounded linear operator from a Banach space $X$ into another Banach space $Y$. Assume the following:
\begin{itemize}
    \item (Weak-integral representation) Let $(\Omega,\mu)$ be a measure space, $X_0$ a dense subset $X$, and $Y^*_0$ a norming subset of $Y^*$. Assume that for each $\omega\in\Omega$ there is a bounded linear operator $S_\omega:X_0\to Y$ such that for each $x\in X_0$ and $y^*\in Y^*_0$ the function $\omega\mapsto \langle S_\omega x , y^*\rangle$ is integrable and we have 
\begin{equation}
\label{assumption:representation}
\langle T x , y^*\rangle=\int_\Omega \langle S_\omega x , y^*\rangle\mathrm{d}\mu(\omega).
\end{equation}
\item (Size condition) For each pair of bounded sequences $x_n\in X_0$ and $y_n^*\in Y_0^*$ we have
   \begin{equation}
\label{assumption:integrability}
\int_\Omega \sup_{n} \vert \langle S_\omega x_n,y^*_n\rangle \vert \mathrm{d}\mu(\omega)<+\infty.
 \end{equation}

\end{itemize}
Then the following hold:
\begin{enumerate} 
    \item If each $S_\omega:X\to Y$ is completely continuous, then $T:X\to Y$ is completely continuous. 
    \item Assuming $X$ is reflexive, if each $S_\omega:X\to Y$ is compact, then $T:X\to Y$ is compact. 
\end{enumerate}
\end{theorem}
\begin{remark}\label{remark:ExpectationBoundedness} We observe that 
 Assumption \eqref{assumption:integrability} holds if and only if there is a constant $C>0$ such that $$
\int_\Omega \sup_{n} \vert \langle S_\omega x_n,y^*_n\rangle \vert \mathrm{d}\mu(\omega)\leq C\sup_{n}\|x_n\| \|y_n^*\|$$
for all pairs of sequences $x_n\in X_0$ and $y_n^*\in Y_0^*$. 
\end{remark}
\begin{remark}Note that we make only the minimal measurability assumption under which the formula \eqref{assumption:representation} makes sense. 
\end{remark}

  \begin{remark}
  Assumption \eqref{assumption:integrability} is necessary in general. For example, let $H$ be a Hilbert space with a countable Hilbert space basis $(e_n)$. 
 Now, the identity operator is not completely continuous, although it has the integral representation
$$
x=\sum_{n=1}^\infty \langle x,e_n\rangle e_n
$$
by means of completely continuous operators $n\mapsto \langle x,e_n \rangle e_n$ by interpreting the summation as an integration over the integers with respect to the counting measure.
\end{remark}
\begin{remark}
   Note that Assumption \eqref{assumption:integrability} is implied by the (stronger) assumption that there is a measurable function $N:\Omega\to [0,+\infty)$ such that $\lVert S_\omega \rVert\leq N(\omega)$ for $\mu$-almost every $\omega \in \Omega$ and 
$$
   \int_\Omega N(\omega) \mathrm{d}\mu(\omega)<+\infty.$$ 
\end{remark}

\subsection{Application to commutators in the Bloom setting}
We illustrate how to use Theorem \ref{thm:bilReprCCont-intro} in the context of Calder\'on--Zygmund theory. The starting point is Hyt\"onen's representation theorem \cite{hytonen_sharp_2012} of CZOs. Versions of this representation theorem have been proved in the multi-parameter \cite{martikainen_representation_2012,ou_multi-parameter_2017}, multilinear \cite{li_bilinear_2019}, operator-valued, non-commutative \cite{hanninen_operator-valued_2016,di_plinio_multilinear_2020,di_plinio_multilinear_2020-1} and non-homogeneous settings \cite{herran_dyadic_2016}, for example. One of the applications of these representations is to establish $T(1)$ theorems and weighted bounds for CZOs by means of dyadic shifts and paraproducts. 

A representation theorem for a CZO also yields a representation for their commutators \cite{petermichl_dyadic_2000, holmes_blooms_2016}.
We recall that for a symbol $b\in L^1_{\mathrm{loc}}$ and a linear operator $T$, their commutator is defined, formally, pointwise by 
$$
[b,T]f(x) := b(x)Tf(x) - T(bf)(x).
$$ 
A combination of Nehari's theorem \cite{nehari_bounded_1957} on Hankel operators with the $H^1$-$\mathrm{BMO}$ duality of Fefferman--Stein \cite{fefferman_hp_1972} shows that the commutator of the Hilbert transform is $L^2$-to-$L^2$ bounded if and only if $b\in\mathrm{BMO}$. The higher dimensional result with the Riesz transforms is due to Coifman, Rochberg and Weiss \cite{coifman_factorization_1976}. In the off-diagonal case $q>p$, the $L^p$-to-$L^q$ boundedness of $[b,T]$ is due to Janson \cite{janson_mean_1978}, and is characterized by $b\in \mathrm{BMO}^{\alpha}$, for $\alpha = 1/p-1/q$. The space $\mathrm{BMO}^{\alpha}$ coincides with the homogeneous H\"older space $\dot{C}^{0,\alpha}$, by Meyers \cite{meyers_mean_1964}. Compactness in this regime is characterized through the corresponding vanishing condition $\mathrm{VMO}^{\alpha}$ and is due to Guo et al.  \cite{guo_boundedness_2021,hytonen_fractional_2023}.  

In the opposing off-diagonal regime $q<p$, boundedness was characterized by Hyt\"onen \cite{hytonen_lp--lq_2021} through the condition $b\in \dot{L}^r$, where $1/q=1/r+1/p$, and in this regime boundedness is equivalent to compactness, as shown in \cite{hytonen_lp--lq_2023}. The proof strategy of \cite{hytonen_lp--lq_2023} is based on the density $C^{\infty}_c$ in $\dot{L}^r.$
A simplified approach is in \cite{oikari_note_2025}, where it was shown that the above compactness results in any of the three regimes ``$q>p$", ``$q=p$" and ``$q<p"$ implies the compactness results in the other two. The approach in \cite{oikari_note_2025} is based on the density of $C^{\infty}_c$ in each of $\mathrm{VMO},$ $\mathrm{VMO}^{\alpha}$ and $\dot{L}^{r}$. 
	In the Bloom setting (see below), the existence of an appropriate shared dense subspace for the corresponding symbol spaces remains open. Hence, the strategy of \cite{oikari_note_2025} is not available. Neither it is known if $C^{\infty}_c$ (or an appropriate substitute thereof) is dense in the class of symbols satisfying \eqref{eq:SharpMaxNu} (the class characterizing Bloom boundedness in the regime 
    ``$q<p$") and hence the approach of \cite{hytonen_lp--lq_2023} is not available either. This motivates the use of heavier tools, e.g. representation theorems, and herein comes Theorem \ref{thm:bilReprCCont-intro}.

The ``Bloom research line" initiated by Bloom \cite{bloom_commutator_1985} characterizing the $L^p(\mu)$-to-$L^p(\lambda)$ boundedness of the commutator of the Hilbert transform for Muckenhoupt weights $\mu,\lambda\in A_p$ and $p\in (1,\infty).$ The higher dimensional cases with the Riesz transforms are due to Holmes--Lacey--Wick \cite{holmes_blooms_2016, holmes_commutators_2017}. The characterization of $L^p(\mu)$-to-$L^p(\lambda)$ compactness followed in Lacey-Li \cite{lacey_compactness_2022}.
In the Bloom off-diagonal setting we ask for $L^p(\mu)$-to-$L^p(\lambda)$ boundedness or compactness, for $p,q\in (1,\infty)$ and $\mu\in A_p$ and $\lambda\in A_q$.
The $q>p$ case, for both boundedness and compactness, is covered in \cite{hytonen_fractional_2023}. 
Summarizing, in the range $q\geq p$, the commutator is $L^p(\mu)$-to-$L^{q}(\lambda)$ bounded iff $b\in\mathrm{BMO}^{\alpha}(\nu)$, and $L^p(\mu)$-to-$L^{q}(\lambda)$ compact iff $b\in\mathrm{VMO}^{\alpha}(\nu)$, where $\alpha=1/p-1/q$ and the Bloom weight $\nu$ is defined through the relation
\begin{align}\label{eq:BloomWeight}
    \nu^{1/p+1/q'} := \mu^{1/p}\lambda^{-1/q}.
\end{align}
We direct the reader to \cite{hytonen_fractional_2023} for the definitions of these weighted BMO and VMO spaces. They are not used in any way in the present article. 

In the regime $q<p$, the
$L^p(\mu)$-to-$L^{q}(\lambda)$, boundedness was characterized in \cite{hanninen_weighted_2025} through the condition
\begin{align}\label{eq:SharpMaxNu}
    M^{\#}_{\nu}b := \sup_{Q}\frac{1_Q}{\nu(Q)}\int_Q|b-\langle b\rangle_Q| \in L^r(\nu),
\end{align}
where $\nu$ is as on the line \eqref{eq:BloomWeight},
and it was conjectured that boundedness in fact implies compactness -- mirroring the unweighted case \cite{hytonen_lp--lq_2023}. However, the strategies used in the absence of weights, as discussed two paragraphs above,  are unavailable in the presence of weights, and a different approach is needed. In this paper we use the \emph{principle of compactness via weak-integral representation} (Theorem \ref{thm:bilReprCCont-intro}). Combined with a dyadic representation theorem, namely that of Herr\'{a}n--Hyt\"onen \cite{herran_dyadic_2016}, we prove the following result:

\begin{theorem}\label{thm:SuperDiagBloomCompIntro} Let $1<q<p<\infty$, and let $\mu\in A_p$ and $\lambda\in A_q$. Let $T$ be a non-degenerate CZO as in Section \ref{sect:StructureT} below, and let $b$ be a locally integrable function. Then, the commutator $[b,T]:L^p(\mu)\to L^q(\lambda)$ is bounded if and only if it is compact.
\end{theorem}

\subsection*{Acknowledgements} The authors thank Emiel Lorist, Lassi Paunonen, and Oscar Blasco for helpful discussions.

T.O. was supported by the Research Council of Finland, projects 
360184 and 371637. He is a member of the Finnish Centre of Excellence in Randomness and Structures.

\section{Compactness via weak-integral representation}
First, we prove Theorem \ref{thm:bilReprCCont-intro}, motivated and stated in the introduction.
\begin{proof}[Proof of Theorem \ref{thm:bilReprCCont-intro}.]
We verify the point $(1).$
We need to prove that if $X\ni x_n\to x$ weakly then $Tx_n\to Tx$ in norm. First, we notice that this is equivalent to the property that if $X_0\ni x_n\to 0$ weakly, then $Tx_n\to 0$ in norm, which follows from the following:
\begin{itemize}
    \item 

Since $T$ is linear, it is completely continuous at every $x\in X$ if and only if it is completely continuous at $x=0$. \item  
   
  By assumptions, $T$ is a bounded linear operator and $X_0$ is dense in $X$. Therefore, the following are equivalent: \begin{itemize}
    \item 
$x_n\to 0$ weakly implies $Tx_n\to 0$ in norm for all sequences $x_n\in X$,\item  $x_n\to 0$ weakly implies $Tx_n\to 0$ in norm for all sequences $x_n\in X_0$.\end{itemize}  Indeed, assume that that $x_n\to 0$ weakly implies $Tx_n\to 0$ in norm for all sequences $x_n\in X_0$. Let $x_n\in X$ be a sequence such that $x_n\to 0$ weakly. Choose a sequence $x_n'\in X_0$ such that $\lVert x_n'-x_n \rVert_X\to 0$. Now, $x_n'\to 0$ weakly by triangle inequality and hence by assumption $Tx_n'\to 0$ in norm. Therefore, by triangle inequality and boundedness and linearity of $T$, we have $Tx_n\to 0$ in norm.
\end{itemize}

Next, we prove that  if $X_0\ni x_n\to 0$ weakly, then $Tx_n\to 0$ in norm. Assume that $X_0\ni x_n\to 0$ weakly. By the uniform boundedness principle, $\|x_n\|\lesssim 1$. By the assumption that $Y^*_0$ is norming, for each $x_n\in X$ there is $y^*_n\in Y^*_0$ with $\|y^*_n\|\leq 1$ such that
$$
\|Tx_n\|_Y\leq |\langle Tx_n,y_n^*\rangle|+\frac{1}{n}.
$$
By the assumed integral representation, we have 
$$
|\langle Tx_n,y_n^*\rangle|\leq \int_\Omega |\langle S_\omega x_n,y^*_n\rangle|\mathrm{d}\mu(\omega).
$$
By assumption, each $S_\omega$ is completely continuous and hence $$\lim_{n\to \infty} |\langle S_\omega x_n,y^*_n\rangle| \leq \lim_{n\to \infty} \|S_\omega x_n\| \sup_n \|y^*_n\|=0,$$
and moreover, by assumption, we have 
$$
\int_\Omega \sup_{n}|\langle S_\omega x_n,y^*_n\rangle|\mathrm{d}\mu(\omega)<+\infty.
$$
Thus, by the dominated convergence theorem we obtain
$$
\lim_{n\to \infty} \int_\Omega |\langle S_\omega x_n,y^*_n\rangle|\mathrm{d}\mu(\omega)=\int_\Omega \lim_{n\to \infty} |\langle S_\omega x_n,y^*_n\rangle|\mathrm{d}\mu(\omega)=0.
$$
This concludes the verification of $(2).$

Lastly, the point $(2)$ follows immediately by Lemma \ref{lem:Comp=AbsCont}, which states the equivalence of compactness and complete continuity on reflexive spaces.
\end{proof}

In this paper we will illustrate the application of the theorem in the special case of representation by uniformly bounded operators over a finite measure space, which is a special case worth writing out:
\begin{corollary}[Bilinear integral representation preserves complete continuity]\label{cor:bilReprCCont}Let $T:X\to Y$ be a linear operator from a normed space $X$ into another normed space $Y$. Let $X_0$ be a dense subset of $X$ and $Y^*_0$ a norming subset of $Y^*$. Let $(\Omega,\mathcal{F},\mu)$ be a  measure space.

Assume that for each $\omega\in\Omega$ there is a linear operator $S_\omega:X_0\to Y$ such that for each $x\in X_0$ and $y^*\in Y^*_0$ the function $\omega\mapsto \langle S_\omega x , y^*\rangle$ is integrable and
$$
\langle T x , y^*\rangle=\int_\Omega \langle S_\omega x , y^*\rangle\mathrm{d}\mu(\omega).
$$

Assume moreover that
$$
\mu(\Omega)<+\infty\qquad\text{and} \qquad\sup_{\omega\in \Omega} \lVert S_\omega \rVert<+\infty.
$$

Then, if each $S_\omega:X\to Y$ is completely continuous, then $T:X\to Y$ is completely continuous.
\end{corollary}
\begin{proof}
This follows by noticing that
$$
\int_\Omega \sup_{n} \vert \langle S_\omega x_n,y^*_n\rangle \vert \mathrm{d}\mu(\omega)\leq \sup_n \lVert x_n \rVert \lVert y^*_n \rVert\sup_{\omega\in \Omega} \lVert S_\omega \rVert \cdot \mu(\Omega)<\infty.
$$
\end{proof}
The following well-known result summarizes the most important connection between complete continuity and compactness of operators. We present its proof for the reader's convenience.
\begin{lemma}\label{lem:Comp=AbsCont}Let $T:X\to Y$ be a bounded linear operator from a Banach space $X$ into another Banach space $Y$. Then the following hold:
\begin{itemize}
    \item If $T$ is compact, then $T$ is completely continuous.
    \item Assume $X$ is reflexive. If $T$ is completely continuous, then $T$ is compact.
\end{itemize}
\end{lemma}
\begin{remark}In fact, the compactness and complete continuity of a bounded linear operator $T:X\to Y$ from a Banach space $X$ to any Banach space $Y$ are equivalent if and only if the space $X$ contains no isomorphic copy of $\ell^1$ (Corollary 5 in \cite{gutierrez_weakly_1993}). 
\end{remark}
\begin{proof}{\it Claim: ``If $T$ is compact, then $T$ is completely continuous.''} Assume that $T$ is compact. Assume that $x_n\to x$ weakly. We need to establish that $Tx_n$ converges to $Tx$ in norm. By Urysohn's subsequence principle, this is the case if and only if every subsequence $Tx_{n_1(k)}$ of $Tx_n$ has a further subsequence $Tx_{n_2(k)}$ that converges to $Tx$ in norm. 

Let $Tx_{n_1(k)}$ be an arbitrary subsequence of $Tx_n$. By the uniform boundedness principle, $x_n$ is norm-bounded. Thus, by compactness of $T$, there is a further subsequence $x_{n_2(k)}$ such that $Tx_{n_2(k)}$ converges to $y$ in norm. Since $x_n\to x$ weakly, we have
$$
\langle y-Tx,y^*\rangle=\lim_{k\to \infty} \langle Tx_{n_2(k)}-Tx,y^*\rangle = \lim_{k\to \infty}\langle x_{n_2(k)}-x,T^*y^*\rangle =0
$$
for every $y^*\in Y^*$ and thus $y-Tx=0$ by the Hahn--Banach theorem. We have now established that every subsequence $Tx_{n_1(k)}$ has a further subsequence $Tx_{n_2(k)}$ such that $Tx_{n_2(k)}$ converges to $Tx$ in norm. 

{\it Claim: ``Assuming $X$ is reflexive, if $T$ is completely continuous, then $T$ is compact.''} Assume that $T$ is completely continuous on a reflexive space $X$. Assume that $x_n$ is norm-bounded. We need to establish that $Tx_n$ has a convergent subsequence. By the Banach--Alaoglu theorem, the unit ball of the continuous dual space is weak-star compact. Since $X^{**}=X$, the weak-star and weak topology on $X$ coincide and hence the closed unit ball $B_X$ is in fact weakly compact and thus the sequence $x_n$ is contained in a weakly compact set. By Eberlein--\v Smulian theorem, each sequence in a (relatively) weakly compact set has a weakly convergent subsequence and so there is a subsequence $x_{n(k)}$ of $x_n$ that converges weakly. By complete continuity, $Tx_{n(k)}$ converges in norm.
\end{proof}

\section{Bloom compactness of commutators in the regime $q<p$}
In this section we apply Theorem \ref{thm:bilReprCCont-intro} to provide the missing case in the characterization of the Bloom compactness of commutators of CZOs in the regime $q<p$. Namely, we prove the following extended version of Theorem \ref{thm:SuperDiagBloomCompIntro}, where the implication $i)\Rightarrow iii)$ is the new contribution.

\begin{theorem}\label{thm:SuperDiagBloomComp} Let $1<q<p<\infty$ and $r$ be defined by the relation $1/q = 1/r+1/p$. Let $T$ be a non-degenerate CZO as in Section \ref{sect:StructureT} below. Let $\mu\in A_p$, $\lambda\in A_q$ and $\nu$ be the Bloom weight \eqref{eq:BloomWeight}. Let $b$ be a locally integrable function, and $M^{\#}_{\nu}b$ be as in \eqref{eq:SharpMaxNu}. Then, the following are equivalent: 
\begin{itemize}
  \item[$i)$] $M^{\#}_{\nu}b\in L^r(\nu),$
    \item[$ii)$] $[b,T]:L^p(\mu)\to L^q(\lambda)$ is bounded,
    \item [$iii)$]$[b,T]:L^p(\mu)\to L^q(\lambda)$ is compact.
\end{itemize}
\end{theorem}

The implication $iii)\Rightarrow ii)$ is automatic (all compact operators are bounded), and the equivalence $ii)\Leftrightarrow i)$ of Theorem \ref{thm:SuperDiagBloomComp} is in \cite{hanninen_weighted_2025} and only $ii)\Rightarrow i)$ uses the non-degeneracy of $T$. Hence, to establish Theorem \ref{thm:SuperDiagBloomComp}, it remains to prove $i)\Rightarrow iii)$, which is the content of the following Proposition \ref{prop:BloomCompSufficiency}.
Note that this implication does not use the non-degeneracy assumption either.

\begin{proposition}\label{prop:BloomCompSufficiency} Let $1<q<p<\infty$ and $r$ be defined by the relation $1/q = 1/r+1/p$. Let $T$ be a CZO as in Section \ref{sect:StructureT} below. Let $\mu\in A_p$, $\lambda\in A_q$ and $\nu$ be the Bloom weight \eqref{eq:BloomWeight}. If $M^{\#}_{\nu}b\in L^r(\nu)$, then $[b,T]:L^p(\mu)\to L^q(\lambda)$ is compact.
\end{proposition}

\subsection{Structural assumptions on $T$}\label{sect:StructureT}
We assume that $T$ is a Calder\'on--Zygmund operator on $\mathbb{R}^n$. This means that $T:L^2(\mathbb{R}^n)\to L^2(\mathbb{R}^n)$ is a bounded linear operator such that
 \begin{align}\label{eq:KernelFml}
Tf(x) = \int_{\mathbb{R}^n}K(x,y)f(y) \,\mathrm{d}y,\qquad x\not\in\mathrm{supp}(f),
 \end{align}
 holds for linear combinations of indicators of cubes.
The kernel $K$ above satisfies the following size and smoothness conditions,
\begin{align}
      |K(x,y)| &\leq \frac{C_0}{|x-y|^{n}}, \label{eq:kernel:size} \\ 
  |K(x,y)-K(x',y)| + |K(y,x)-K(y,x')| &\leq \frac{C_{\omega}}{|x-y|^{n}} \omega\left(\frac{|x-x'|}{|x-y|}\right), \label{eq:kernel:smoothness}
\end{align}
  for $x,x',y\in\mathbb{R}^n$ and when $|x-x'|\leq \frac{1}{2}|x-y|$.
The modulus $\omega$ is assumed to be doubling, non-decreasing and to satisfy the following modified Dini condition 
 \begin{align}\label{eq:DiniModified}
     \int_0^1\omega(t)\left(1+\log\left(\frac{1}{t}\right)\right)\frac{\mathrm{d}t}{t} < \infty.
 \end{align}
 This condition ensures the convergence of the series of operator norms of the shifts in Theorem \ref{thm:ReprThmFigiel} below (see also Lemma \ref{lem:ShiftSeriesSums}) and of the series of their commutators with $b$ (see Section \ref{sect:Shifts}), and we have no other use for it.

\subsection{Dyadic multiscale resolution}
We recall basic notions of dyadic analysis.
Given a cube $I\in\mathcal{D}$ in a fixed dyadic lattice $\mathcal{D}$, let $I^{(1)}$ denote the parent cube of $I$, i.e. the smallest cube $P\in\mathcal{D}$ so that $I\subsetneq P.$ 
We define recursively $I^{(i+1)} = (I^{(i)})^{(1)}$ the grandparent cubes.

We denote the martingale differences with 
\begin{align}
D_If := \sum_{\substack{I'\in \mathcal{D}\\ (I')^{(1)} = I}}\left(\langle f\rangle_{I'}-\langle f\rangle_{I}\right)1_{I'},
\end{align}
which expand in terms of Haar functions as follows.

\begin{lemma}[Haar functions]\label{lem:HaarBasis} Associated to a given cube $I\in \mathcal{D}$ there are $\eta=1,\dots,2^{d}-1$ Haar functions $h_I^{\eta}$ with the following properties: 
\begin{itemize}
    \item $|h_I^{\eta}| \leq 1_I|I|^{-1/2}$,
    \item $\langle h_I^{\eta},h_P^{\theta}\rangle = \delta_{J,P}\delta_{\eta,\theta}$,
    \item $D_If = \sum_{\eta=1}^{2^d-1}\langle f,h_I^{\eta}\rangle h_I^{\eta}$.
\end{itemize}
\end{lemma}

Given a fixed cube $H\in\mathcal{D}$, denote the martingale projections to the $j$th generation descendants and to the first $i$ generations of descendants (including $H$ itself) with 
\begin{align}
    D_H^{(j)}f &:= \sum_{I^{(j)} = H}D_If,\qquad P_H^{(i)}f := \sum_{j=0}^{i-1}D_H^{(j)}f.\label{eq:defDP}
\end{align}
The notion of good cubes is involved in the representation. 
\begin{definition} A cube $I\in\mathcal{D}$ is said to be $r$-good, for $r\geq 2$, if $\mathrm{dist}(I,(I^{(r)})^c)\geq \frac{1}{4}\ell(I^{(r)}),$ where $I^{(r)}\in\mathcal{D}$ is the cube s.t. $I\subset I^{(r)}$ and $\ell(I) = 2^{-r}\ell(I^{(r)}).$
\end{definition}
The martingale projection to $r$th generation $r$-good descendants is
\begin{align}
    D_{H}^{(r,\mathrm{good})}f := \sum_{\substack{I^{(r)} = H \\ I\,r\text{-good}}}D_If.
\end{align}

The following dyadic representation of the bilinear form of an $L^2(\mu)$ bounded linear operator is from \cite[Theorem 1.1.]{herran_dyadic_2016}. It holds for all $\sigma$-finite Borel measure $\mu$ but we only write it out for the Lebesgue measure.

\begin{theorem}\label{thm:ReprThmFigiel} Let $T:L^2\to L^2$ be a bounded linear operator and $f,g$ test functions and $r\geq 2$ an integer. Then,
\[
\langle Tf, g\rangle = \frac{1}{\pi_{\mathrm{good}}}\mathbb{E}_{\sigma}\sum_{\substack{k\in\mathbb{Z} \\k\not=0}}\left( \langle R_k^{\sigma}f, g\rangle + \langle Q_k^{\sigma}f, g\rangle \right)  + \langle \widetilde{\Pi}_{T1}^{\sigma}f, g\rangle +\langle f, \widetilde{\Pi}_{T^*1}^{\sigma}g\rangle,
\]
where $\pi_{\mathrm{good}} = 2^{-d}$, the expectation $\mathbb{E}_{\sigma}$ is over a random choice of dyadic lattices $\mathcal{D}^{\sigma}$ on $\mathbb{R}^n$, and for each fixed $\mathcal{D}^{\sigma} =:\mathcal{D}$, the model operators are given by 
\begin{align}
\widetilde{\Pi}_{T1}f &= \sum_{H}D_H^{(r,\mathrm{good})}T1\langle f\rangle_H \label{eq:ModelParaProd},  \\
    R_1f &= \sum_{H} P_H^{(r+1)}TD_{H}^{(r,\mathrm{good})}f \label{eq:ModelR1},\\ 
    R_kf &=   \sum_{|m|\sim 2^{k-2}}\sum_{H\,k\text{-good}}P_{H\dot + m}^{(r+1)}TD_{H}^{(r,\mathrm{good})}f,\quad k\geq 2 \label{eq:ModelRk},\\ 
    Q_{k}f&=  \frac{1}{\pi_{\mathrm{good}}}\sum_{|m|\sim 2^{k-2}}\sum_{H\,k\text{-good}} \langle TD_H^{(r,\mathrm{good})}f, 1_{H\dot+m}\rangle\left(\frac{1_{H\dot+m}}{|H\dot+m|}-\frac{1_H}{|H|}\right),\quad k\geq 2,\label{eq:ModelQ_k}
\end{align}
and $Q_1:=0$, as in \cite{herran_dyadic_2016}. The operators $R_k,Q_k$, for $k\leq -1$, are similar to the adjoints of $R_{-k},Q_{-k}$ and their analysis is similar to what we will do with $k\geq 1$. We omit their definition here and refer to \cite[Section 4]{herran_dyadic_2016}. Moreover, we have reserved the notation $\Pi$ for the standard paraproduct (see \eqref{eq:defn:paraproduct1} below), using $\widetilde{\Pi}$ only for the special paraproduct involving $r$-goodness.
\end{theorem}

The following lemmas control the model operators of Theorem \ref{thm:ReprThmFigiel}.

\begin{lemma}[\cite{herran_dyadic_2016}]\label{lem:ShiftSeriesSums} Let $T$ be a CZO as in Section \ref{sect:StructureT} satisfying the modified Dini condition \eqref{eq:DiniModified}. Let $s\in (1,\infty)$ and $w\in A_s.$ Then, 
\begin{align}
    &\sum_{k\geq 1}\|R_k\|_{L^s(w)\to L^s(w)} \lesssim_{\omega,[w]_{A_s}} 1, \label{eq:ShiftSeriesBound} \\ 
    &\sum_{k\geq 1}\|Q_k\|_{L^s(w)\to L^s(w)} \lesssim_{\omega,[w]_{A_s}} 1 \label{eq:QShiftSeriesBound}.
\end{align}
\end{lemma}

 \begin{lemma}[\cite{herran_dyadic_2016}]\label{lem:ParapProductBoundedness}  Let $s\in (1,\infty)$ and $w$ be a weight and $T$ be a bounded CZO as in Section \ref{sect:StructureT}. Then,
     \begin{align}\label{eq:ParaproductBound}
   \|\widetilde{\Pi}_{T1}\|_{L^s(w)\to L^s(w)} \lesssim_{\|b\|_{\mathrm{BMO}},[w]_{A_s}} 1.
 \end{align}
 \end{lemma}

\subsection{Dyadic paraproducts} A product of two functions can be expanded as
\begin{align}\label{eq:product->Paraproduct}
    b\cdot f 
= \Gamma_{b}f + \Pi_{b}f + \Pi_{f}b
\end{align}
 with respect to a fixed dyadic lattice $\mathcal{D}$ in terms of paraproducts
\begin{align}
    \Gamma_{b}f :=  \Gamma_{b}^{\mathcal{D}}f&:= \sum_{I\in\mathcal{D}}D_IbD_If, \label{eq:defn:paraproduct1} \\
    \Pi_{b}f:= \Pi_{b}^{\mathcal{D}}f&:= \sum_{I\in\mathcal{D}}D_Ib\langle f\rangle_I. \label{eq:defn:paraproduct2}
\end{align}
The identity \eqref{eq:product->Paraproduct} follows by telescoping the martingale differences, see e.g. \cite{holmes_blooms_2016}.

The following weighted square function plays an important role in addressing their boundedness and compactness
\begin{align}\label{eq:SquareFuncNu}
     S_{\nu,\mathcal{D}}^{\eta}b &=  \left(\sum_{I\in\mathcal{D}} \left|\langle b, h_I^{\eta}\rangle \frac{|I|^{1/2}}{\nu(I)}\right|^21_I \right)^{1/2},\qquad \eta = 1,\dots, 2^{d}-1.
\end{align}
These are comparable in norm with the weighted sharp maximal function by the following result established by H\"anninen, Lorist, and Sinko (to appear in arXiv):
\begin{lemma}\label{lem:square} Let $\mathcal{D}$ be a dyadic lattice.  Let $1<q<p<\infty$ and $r$ be defined by the relation $1/q = 1/r+1/p$ and $\nu$ be the Bloom weight \eqref{eq:BloomWeight}. Then,
\begin{align*}
     \|M^{\#}_{\nu,\mathcal{D}}b\|_{L^{r}(\nu)} \sim_{\nu} 
     \sum_{\eta=1}^{2^d-1}\|S_{\nu,\mathcal{D}}^{\eta}b\|_{L^{r}(\nu)}.
\end{align*}
\end{lemma}

\begin{lemma}\label{lem:ParaProduct=Compact} Let $\mathcal{D}$ be a dyadic lattice.  Let $1<q<p<\infty$ and $r$ be defined by the relation $1/q = 1/r+1/p$ and $\nu$ be the Bloom weight \eqref{eq:BloomWeight}. Then,
\begin{equation}\label{eq:lem:ParaProduct=Compact}
\begin{split}
       \|\Gamma_{b}^{\mathcal{D}}\|_{L^p(\mu)\to L^{q}(\lambda)} &+ \|\Pi_{b}^{\mathcal{D}}\|_{L^p(\mu)\to L^{q}(\lambda)} 
    \lesssim_{[\mu]_{A_p(\mathcal{D})},[\lambda]_{A_q(\mathcal{D})},\nu} \sum_{\eta=1}^{2^d-1}\|S_{\nu,\mathcal{D}}^{\eta}b\|_{L^{r}(\nu)},
\end{split}
\end{equation}
where the implicit constant is independent of $\mathcal{D}.$
Moreover, if the right-hand side is finite, then
$\Gamma_{b}^{\mathcal{D}},\Pi_{b}^{\mathcal{D}}:L^{p}(\mu)\to L^q(\lambda)$ are compact. 
\end{lemma}
\begin{proof}  The bound \(
 \|\Pi_{b}^{\mathcal{D}}\|_{L^p(\mu)\to L^{q}(\lambda)}\lesssim_{[\mu]_{A_p(\mathcal{D})},[\lambda]_{A_q(\mathcal{D})}} \|M^{\#}_{\nu,\mathcal{D}}b\|_{L^{r}(\nu)}
\) is \cite[Theorem 3.10.]{hanninen_weighted_2025} so the claimed bound, for this term, follows from Lemma \ref{lem:square}. For the other term,
by duality, we start estimating integral pairings,
\begin{align}\label{eq:TermGamma1}
    |\langle \Gamma_bf, g \rangle|&\leq \int\sum_{I\in\mathcal{D}}|D_Ib||D_If| |g|1_I \leq
\sum_{\eta,\theta = 1}^{2^{d}-1}\sum_{I\in\mathcal{D}}|\langle b,h_I^{\eta}\rangle||\langle f,h_I^{\theta}\rangle| \langle |g|\rangle_I. 
\end{align}
By H\"older's inequality, $\nu =\nu^{1/r}\mu^{1/p}\lambda^{-1/q}$ and $1=\frac{1}{r}+\frac{1}{p}+\frac{1}{q'}$ we have 
\begin{multline}\label{eq:TermGamma11}
\sum_{I\in\mathcal{D}}|\langle b,h_I^{\eta}\rangle||\langle f,h_I^{\theta}\rangle| \langle |g|\rangle_I  =\int\sum_{I\in\mathcal{D}}|\langle b,h_I^{\eta}\rangle|\frac{|I|^{1/2}}{\nu(I)} 1_I|\langle f,h_I^{\theta}\rangle\frac{1}{|I|^{1/2}} \langle |g|\rangle_I 1_I\,\mathrm{d}\nu \\ 
    \leq \int\left( \sum_{I\in\mathcal{D}}|\langle b,h_I^{\eta}\rangle|^2\frac{|I|}{\nu(I)^2}1_I\right)^{1/2} \left( \sum_{I\in\mathcal{D}}|\langle f,h_I^{\theta}\rangle|^2\frac{1_I}{|I|}\right)^{1/2} M_{\mathcal{D}}g \,\mathrm{d}\nu \\
    = \int S_{\nu,\mathcal{D}}^{\eta}bS_{\mathcal{D}}^{\theta}fM_{\mathcal{D}}g \,\mathrm{d}\nu = \int S_{\nu,\mathcal{D}}^{\eta}b\nu^{1/r}S_{\mathcal{D}}^{\theta}f\mu^{1/p}M_{\mathcal{D}}g \lambda^{-1/q}\,\mathrm{d} x \\ 
    \leq \|S_{\nu,\mathcal{D}}^{\eta}b\|_{L^{r}(\nu)} \|S_{\mathcal{D}}^{\theta}f\|_{L^p(\mu)}\|M_{\mathcal{D}}g\|_{L^{q'}(\lambda^{-q'/q})}. 
\end{multline}
The proof of the bound \eqref{eq:lem:ParaProduct=Compact} is concluded by the weighted bounds for square and maximal functions.

It remains to show that \eqref{eq:lem:ParaProduct=Compact} implies compactness.
Let $\mathcal{D}_M\uparrow\mathcal{D}$ where each $\mathcal{D}_M$ is finite and $h_M := \sum_{Q\in\mathcal{D}\setminus\mathcal{D}_M}D_Qb$. Using that $\Delta_I(\Delta_J) = \Delta_I$, if $I=J$, and otherwise zero,  
\[
(\Pi_{b,\mathcal{D}} - \Pi_{b,\mathcal{D}_M})f = \sum_{I\in\mathcal{D}\setminus\mathcal{D}_M}D_Ib\langle f\rangle_I = \sum_{I\in\mathcal{D}}D_Ih_M\langle f\rangle_I = \Pi_{h_M,\mathcal{D}}f.
\]
Hence 
\[
\| \Pi_{b,\mathcal{D}} - \Pi_{b,\mathcal{D}_M} \|_{L^p(\mu)\to L^{q}(\lambda)} =\| \Pi_{h_M,\mathcal{D}} \|_{L^p(\mu)\to L^{q}(\lambda)}\lesssim \sum_{\eta=1}^{2^{d}-1}\|S_{\nu,\mathcal{D}}^{\eta}h_M\|_{L^r(\nu)}.
\]
To see that the right-hand side tends to zero, note first that 
\[
L^r(\nu)\ni S_{\nu,\mathcal{D}}^{\eta}b\geq S_{\nu,\mathcal{D}}h_M = S_{\nu,\mathcal{D}\setminus\mathcal{D}_M}b\to_M 0.
\]
Hence $\lim_{M\to\infty}\|S_{\nu,\mathcal{D}}h_M\|_{L^r(\nu)}\to 0$ by the dominated convergence theorem.
Since $\Pi_{b,\mathcal{D}_M}$ are compact, $\Pi_{b,\mathcal{D}}$ is compact by being approximable by compact operators. The term $\Gamma_{b,\mathcal{D}}$ is handled completely similarly. 
\end{proof}

\begin{proof}[Proof of Proposition \ref{prop:BloomCompSufficiency}]  We mainly follow the approach of \cite{holmes_commutators_2017}. Some of the steps in the decompositions we perform below are slightly different but this is more a matter of taste rather than inventing new ways to bound. 

\subsection*{Step 1:  Reduction to a dyadic model of the commutator} 
By Theorem \ref{thm:ReprThmFigiel} we write out $T$ in terms of shifts and paraproducts
\[
\langle Tf,g\rangle = \mathbb{E}_{\sigma} \sum_{k\not=0}\left\langle R_k^{\sigma} f,g \right\rangle + \sum_{k\not=0}\left\langle Q_k^{\sigma} f,g \right\rangle + \langle \widetilde{\Pi}_{T1}^{\sigma}f, g\rangle +\langle \left(\widetilde{\Pi}_{T^*1}^{\sigma}\right)^*f, g\rangle.
\]
Thus,
\begin{align*}
   \langle [b,T]f,g\rangle &= \mathbb{E}_{\sigma} \left\langle \sum_{k\not=0}\left[b,R_k^{\sigma}\right] f,g \right\rangle + \left\langle \sum_{k\not=0}\left[b,Q_k^{\sigma}\right] f,g \right\rangle \\ 
   &\qquad\qquad+ \left\langle \left[b, \widetilde{\Pi}_{T1}^{\sigma}\right]f, g\right\rangle + \left\langle \left[b,\left(\widetilde{\Pi}_{T^*1}^{\sigma}\right)^*\right]f, g\right\rangle.
\end{align*}
By Theorem \ref{thm:bilReprCCont-intro} it remains to verify that the above commutators are compact and uniformly bounded (in $\sigma$).  Fix $\sigma$ and denote $\mathcal{D} := \mathcal{D}^{\sigma}$, also dropping $\sigma$ from the shift and paraproduct notation.

\subsection*{Step 2: The dyadic models are compact}
We analyze the terms $k\geq 1$ for the shifts $R_k$ and the paraproduct $\widetilde{\Pi}_{T1}$; the indices $k\leq -1$, the $Q_k$ and $(\widetilde{\Pi}_{T^*1})^*$ are handled analogously.
Thus, the rest of the proof consists of verifying that 
\begin{align}
    \sum_{k\geq 1}\left[b, R_k\right]\text{ and }\left[b, \widetilde{\Pi}_{T1}\right] \text{ are compact and bounded.}
\end{align}

\subsection{Paraproducts}
Adding and subtracting averages of $b$ write 
\[
\left[b, \widetilde{\Pi}_{T1}\right]f = \sum_{Q}\beta_Q^{(r)}(b-\langle b\rangle_Q)\langle f\rangle_Q - \sum_{Q}\beta_Q^{(r)}\langle(b-\langle b\rangle_Q)f\rangle_Q =: Af - Bf,
\]
where $\beta_Q^{(r)} = D_Q^{(r,\text{good})}T1$.
\subsubsection*{Term B} We have 
\begin{multline}\label{eq:TermBdecomp}
      Bf =  \sum_{Q}\beta_Q^{(r)}\left\langle\sum_{I\subset Q}D_Ib f\right\rangle_Q 
      = \sum_{Q}\beta_Q^{(r)}\left\langle\sum_{I\subset Q}\sum_{\eta}\langle b,h_I^{\eta}\rangle h_I^{\eta} f\right\rangle_Q \\=\sum_{\eta}\sum_{Q}\beta_Q^{(r)}\frac{1}{|Q|}\sum_{I\subset Q} \langle b,h_I^{\eta}\rangle\langle f,h_I^{\eta}\rangle 
= \sum_{\eta}\sum_{I} \langle b,h_I^{\eta}\rangle \langle f,h_I^{\eta}\rangle \sum_{Q\supset I}\beta_Q^{(r)}\frac{1}{|Q|}.
\end{multline}
We focus on the inner sum.
Let $Q_i$, for $i=1,\dots, 2^{(r-1)d}$, enumerate the $r$th generation good children of $Q$. We make this enumeration so that if $Q,P$ are any two cubes, then $Q_i$ is with respect to $Q$ in the same relative position $P_i$ is with respect to $P$.
Thus, 
\begin{multline}\label{eq:TermPrePP}
    \langle Bf,g\rangle = \sum_{\eta} \sum_{I} \langle b,h_I^{\eta}\rangle \langle f,h_I^{\eta}\rangle \sum_{Q\supset I}\langle \beta_Q^{(r)},g\rangle\frac{1}{|Q|} \\
    = \sum_{\eta}\sum_{\theta}\sum_{i=1}^{2^{(r-1)d}} \left[ \sum_{I} \langle b,h_I^{\eta}\rangle \langle f,h_I^{\eta}\rangle \sum_{Q\supset I}\langle T1, h_{Q_i}^{\theta}\rangle \langle g, h_{Q_i}^{\theta}\rangle\frac{1}{|Q|} \right]
    =: \sum_{\eta}\sum_{\theta}\sum_{i=1}^{2^{(r-1)d}}\langle B_{\eta,\theta,i}f,g\rangle.
\end{multline}
Bound and manipulate,
\begin{multline}\label{eq:TermPrePPPP}
\left|\langle B_{\eta,\theta,i}f,g\rangle\right| \leq 
    \sum_{Q\supset I}|\langle T1, h_{Q_i}^{\theta}\rangle|| \langle g, h_{Q_i}^{\theta}\rangle|\frac{1}{|Q|} \\
    = \sum_{Q\supset I}  \alpha_{Q_i} \langle h_{Q_i}^{\theta},g \rangle \frac{1}{|Q_i|} =  \left\langle \sum_{Q\supset I} \alpha_{Q_i} \langle h_{Q_i}^{\theta},g \rangle \frac{1}{|Q_i|}\right\rangle_I,
\end{multline}
where $\alpha_{Q_j}$ are coefficients defined by the relation 
\[
 0<\alpha_{Q_j} \langle h_{Q_j}^{\theta'},g \rangle \frac{1}{|Q_j|} := |\langle h_{Q_i}^{\eta'}, T1 \rangle||\langle h_{Q_j}^{\theta'},g \rangle| \frac{1}{|Q|}.
\]
By $T1\in\mathrm{BMO}$, $\langle h_{Q_i}^{\theta}, T1 \rangle$ are dyadic Carleson coefficients and their modification as above does not change this. 
Positivity of the summands lets us bound
\begin{align*}
 \left\langle \sum_{Q\supset I} \alpha_{Q_j} \langle h_{Q_j}^{\theta'},g \rangle \frac{1}{|Q_j|}\right\rangle_I \leq  \left\langle \sum_{Q}  \alpha_{Q_j} \langle h_{Q_j}^{\theta'},g \rangle \frac{1}{|Q_j|} \right\rangle_I \leq \inf_{I} M_{\mathcal{D}}(\Pi_{\alpha}g),
\end{align*}
where $\Pi_{\alpha}$ is the paraproduct with symbol $\alpha = \{\alpha_{Q_j}\}.$ 
Paraproducts with BMO symbols are bounded on $L^s(w)$ when $1<s<\infty$ and $w\in A_s$ (see e.g. \cite[Theorem 3.4]{holmes_commutators_2017}, applied with $\mu=\lambda=w$). 

Arguing similarly as for the term \ref{eq:TermGamma1} (replace the $M_{\mathcal{D}}g$ with $M_{\mathcal{D}}(\Pi_{\alpha}g)$ in the bounds) gives    
\begin{align*}
    \left|\langle B_{\eta,\theta,i}f,g\rangle\right| &\leq  \sum_{I} |\langle b,h_I^{\eta}\rangle| |\langle f,h_I^{\theta}\rangle|\inf_{I} M_{\mathcal{D}}(\Pi_{\alpha}g)   \\
      &\lesssim \sum_{\eta=1}^{2^d-1}\|S_{\nu,\mathcal{D}}^{\eta}b\|_{L^{r}(\nu)} \|f\|_{L^p(\mu)}\|g\|_{L^{q'}(\lambda^{-q/q'})}
\end{align*}
where the implicit constant depends on $\mu,\lambda,\nu,T1.$
Thus, 
\begin{align*}
    \|Bf\|_{L^p(\mu)\to L^{q}(\lambda)}\leq \sum_{\eta}\sum_{\theta}\sum_{i=1}^{2^{(r-1)d}} \|B_{\eta,\theta,i}f\|_{L^p(\mu)\to L^{q}(\lambda)}\lesssim\sum_{\eta=1}^{2^d-1}\|S_{\nu,\mathcal{D}}^{\eta}b\|_{L^{r}(\nu)}. 
\end{align*}

Then we argue for compactness $B$. Let $\mathcal{D}_M\uparrow\mathcal{D}$ empty the lattice and notate $b=b_M+h_M$ where $h_M = \sum_{I\in\mathcal{D}\setminus \mathcal{D}_M}D_Ib$. Also notate $Bf = B(b,f)$ and $B_Mf = B(b_M,f).$ By \eqref{eq:TermBdecomp} we have 
\begin{align}
    B(f) - B_M(f) = \sum_{\eta}\sum_{I\in\mathcal{D}} \langle h_M,h_I^{\eta}\rangle \langle f,h_I^{\eta}\rangle \sum_{Q\supset I}\beta_Q^{(r)}\frac{1}{|Q|} = B(h_M,f).
\end{align}
Thus  $\| B - B_M\|_{L^p(\mu)\to L^q(\lambda)}  \lesssim\sum_{\eta=1}^{2^d-1}\|S_{\nu,\mathcal{D}}^{\eta}h_M\|_{L^{r}(\nu)} \to 0$, as $M\to\infty$, by exactly the same argument as in the proof of Lemma \ref{lem:ParaProduct=Compact}. This shows that $B_M$ approximates $B$ in operator norm. It remains to argue that
\[
B_M(f) = \sum_{\eta}\sum_{I\in\mathcal{D}_M} \langle b,h_I^{\eta}\rangle \langle f,h_I^{\eta}\rangle \sum_{Q\supset I}\beta_Q^{(r)}\frac{1}{|Q|}
\]
is compact. The double sum is finite, so it is enough to show that with $\eta,I$ fixed 
\begin{align}
     f\mapsto \langle b,h_I^{\eta}\rangle \langle f,h_I^{\eta}\rangle \sum_{Q\supset I}\beta_Q^{(r)}\frac{1}{|Q|} 
\end{align}
is compact. Compactness follows, since this is a composition of the following compact and bounded maps
\[
\left( f\mapsto \langle b,h_I^{\eta}\rangle \langle f,h_I^{\eta}\rangle \right):L^{p}(\mu)\longrightarrow \mathbb{R},\quad  \Big(a\mapsto a \sum_{Q\supset I}\beta_Q^{(r)}\frac{1}{|Q|}\Big) :\mathbb{R}\longrightarrow L^q(I,\lambda). 
\]
The left map is bounded by the bound \eqref{eq:TermGamma11} and hence compact, since the closed unit ball of $\mathbb{R}$ is sequentially compact. For the second map we show boundedness. Expanding the martingales as Haar functions,
\begin{align*}
    \sum_{Q\supset I}\beta_Q^{(r)}\frac{1}{|Q|}  = \sum_{\theta}\sum_{i= 1}^{2^{(r-1)d}} 2^{rd} \sum_{Q\supset I} \langle T1, h_{Q_i}^{\theta}\rangle  h_{Q_i}^{\theta} \frac{1}{|Q_i|}.
\end{align*}
For the inner sum,
pairing against a test function gives 
\[
\left|\left\langle \sum_{Q\supset I} \langle T1, h_{Q_i}^{\theta}\rangle  h_{Q_i}^{\theta} \frac{1}{|Q_i|}, g\right\rangle\right| \leq \sum_{Q} |\langle T1, h_{Q_i}^{\theta}\rangle| |\langle g, h_{Q_i}^{\theta}\rangle| \frac{1}{|Q_i|}
\]
and following the argument around the line \eqref{eq:TermPrePPPP} shows that this can be written as a paraproduct hitting $g$. By duality, this shows that $\sum_{Q\supset I}\beta_Q^{(r)}\frac{1}{|Q|}\in L^{q}(\lambda)$ and hence that the second map is bounded.

\subsubsection*{Term A} 
Expanding $(b-\langle b\rangle_Q)1_Q$ in martingales, we have 
\begin{multline*}
   Af = \sum_{Q}\beta_Q^{(r)}(\sum_{I\subset Q}D_Ib)\langle f\rangle_Q = \sum_{I}D_Ib\sum_{Q\supset I}\beta_Q^{(r)}\langle f\rangle_Q \\
   = \sum_{I}D_Ib\sum_{Q\supsetneq I^{(r)}}\beta_Q^{(r)}\langle f\rangle_Q + \sum_{I}D_Ib\sum_{I^{(r)}\supset Q \supset I}\beta_Q^{(r)}\langle f\rangle_Q  =: A_1f + A_2f.
\end{multline*}

We look at $A_1$ first.
As $\beta_Q^{(r)}$ is constant on its $k$th generation children, for $k\geq r$; and since cubes that do \textbf{not} satisfy $Q\supsetneq I^{(r)}$ satisfy $\int_I\beta_Q^{(r)} =0$ (either by support or zero-mean condition of $\beta_Q^{(r)}$) we have 
\[
\sum_{Q\supsetneq I^{(r)}}\beta_Q^{(r)} = \left\langle \sum_{Q\supsetneq I^{(r)}}\beta_Q^{(r)}\langle f\rangle_Q\right\rangle_I = \left\langle \sum_{Q}\beta_Q^{(r)}\langle f\rangle_Q\right\rangle_I.
\]
Thus
\begin{align*}
    A_1f = \sum_{I}D_Ib\left\langle \sum_{Q}\beta_Q^{(r)}\langle f\rangle_Q\right\rangle_I = (\Gamma_b\circ \widetilde{\Pi}_{T1})f
\end{align*}
and $A_1$ is compact by Lemmas \ref{lem:ParaProduct=Compact} and \ref{lem:ParapProductBoundedness}.

Then we look at the term $A_2.$ We begin with the pointwise estimate
\begin{align}
     |A_2f|&\leq \sum_{k=0}^r\sum_{I}|D_Ib||D_{I^{(k)}}^{r,\text{good}}T1|\langle |f|\rangle_{I^{(k)}} \nonumber\\
     &\leq \sum_{k=0}^r\sum_{\eta,\theta}\sum_{j=1}^{2^{(r-1)d}}\sum_{I} |\langle b,h_I^{\eta}\rangle h_I^{\eta}|  |\langle T1,h_{I^{(k)}_j}^{\theta}\rangle h_{I^{(k)}_j}^{\theta}| |\langle |f|\rangle_{I^{(k)}} \nonumber\\
     &\lesssim \sum_{k=0}^r\sum_{\eta,\theta}\sum_{j=1}^{2^{(r-1)d}}\sum_{I} |\langle b,h_I^{\eta}\rangle |  |\langle T1,h_{I^{(k)}_j}^{\theta}\rangle| |\langle |f|\rangle_{I^{(k)}} \frac{1_{I^{(k)}}}{|I^{(k)}|}.\label{eq:A2pointwise}
\end{align}
Fix $k\in\{0,\dots,r\}$, $\eta,\theta\in\{1,\dots,2^d-1\}$ and $j\in\{1,\dots,2^{(r-1)d}\}$, and set $\alpha_K := |\langle T1,h_{K_j}^{\theta}\rangle|$ for $K\in\mathcal{D}$. Here, for $K\in\mathcal{D}$, the cubes $K_j$, $j=1,\dots,2^{(r-1)d}$, denote the $r$th generation good children of $K$ (that is, $r$-good cubes $J$ with $J^{(r)}=K$), enumerated as in the treatment of the term $B$. Moreover, this enumeration is done so that $K_j$ is with respect to $K$ in the same relative position for every $K\in\mathcal{D}$ -- in particular, $I^{(k)}_j = (I^{(k)})_j$ in \eqref{eq:A2pointwise}. Since $K\mapsto K_j$ is injective and $K_j\subset K$, for every $K_0\in\mathcal{D}$ we have
\[
\sum_{K\subset K_0}\alpha_K^2\leq \sum_{J\subset K_0}|\langle T1,h_J^{\theta}\rangle|^2\leq \|T1\|_{\mathrm{BMO}}^2|K_0|,
\]
that is, $\alpha=\{\alpha_K\}_{K\in\mathcal{D}}$ is a dyadic Carleson sequence. With $K = I^{(k)}$, the summand on the right-hand side of \eqref{eq:A2pointwise} is the operator $U_k^{\alpha}$ (with coefficients $\langle b,h_I^{\eta}\rangle$) of the following lemma; for $k=0$ it is the operator
\[
f\mapsto \sum_{I} \alpha_I|\langle b,h_I^{\eta}\rangle | \langle |f|\rangle_{I} \frac{1_{I}}{|I|}.
\]
Hence to conclude the compactness of the term $A_2$ it remains to prove the following Lemma \ref{lem:A2model}.

\begin{lemma}\label{lem:A2model} Let $\mathcal{D}$ be a dyadic lattice, $\nu$ be the Bloom weight, $\eta,\theta\in\{1,\dots,2^d-1\}$ and $k\geq 0$ an integer. Let $\alpha=\{\alpha_K\}_{K\in\mathcal{D}}$ be a non-negative sequence with
\[
\|\alpha\|_{\mathrm{Car}}:=\sup_{K_0\in\mathcal{D}}\Big(\frac{1}{|K_0|}\sum_{K\subset K_0}\alpha_K^2\Big)^{1/2}<\infty,
\]
and define
\[
U_k^{\alpha}f := \sum_{I\in\mathcal{D}} |\langle b,h_I^{\eta}\rangle|\, \alpha_{I^{(k)}}\langle |f|\rangle_{I^{(k)}}\frac{1_{I^{(k)}}}{|I^{(k)}|}.
\]
Then
\[
\|U_k^{\alpha}f\|_{L^q(\lambda)}\lesssim_{[\mu]_{A_p},[\lambda]_{A_q}} 2^{kd/2}\|\alpha\|_{\mathrm{Car}}\|S_{\nu,\mathcal{D}}^{\eta}b\|_{L^r(\nu)}\|f\|_{L^p(\mu)},
\]
where the implicit constant is independent of $\mathcal{D}$. Consequently,
\begin{equation}\label{eq:A2bound}
\|A_2f\|_{L^q(\lambda)}\lesssim_{r,\mu,\lambda,\nu}\|T1\|_{\mathrm{BMO}}\sum_{\eta=1}^{2^d-1}\|S_{\nu,\mathcal{D}}^{\eta}b\|_{L^r(\nu)}\|f\|_{L^p(\mu)}.
\end{equation}
Moreover, if the right-hand side is finite, then $A_2:L^p(\mu)\to L^q(\lambda)$ is compact.
\end{lemma}
\begin{proof}
Since $U_k^{\alpha}f\geq 0$, by duality it suffices to bound $\int U_k^{\alpha}f\cdot g$ for non-negative $g\in L^{q'}(\lambda^{1-q'})$. Denote $b_I := |\langle b,h_I^{\eta}\rangle|$ and $c_I:=\alpha_{I^{(k)}}\langle |f|\rangle_{I^{(k)}}$. As $\langle g\rangle_{I^{(k)}}\leq M_{\mathcal{D}}g$ on $I\subset I^{(k)}$ and $\int 1_I\,\mathrm{d}\nu/\nu(I)=1$, we bound
\begin{multline*}
\int U_k^{\alpha}f\cdot g = \sum_{I}b_I c_I\langle g\rangle_{I^{(k)}} = \int\sum_{I}b_I\frac{|I|^{1/2}}{\nu(I)}1_I\cdot c_I\frac{1}{|I|^{1/2}}\langle g\rangle_{I^{(k)}}1_I\,\mathrm{d}\nu \\
\leq \int\left(\sum_{I}b_I^2\frac{|I|}{\nu(I)^2}1_I\right)^{1/2}\left(\sum_{I}c_I^2\frac{1_I}{|I|}\right)^{1/2}M_{\mathcal{D}}g\,\mathrm{d}\nu \\ = 2^{kd}\int \left(S_{\nu,\mathcal{D}}^{\eta}b\right)\left(S_{\mathcal{D}}^{\theta}(\Pi_{\alpha}|f|)\right)M_{\mathcal{D}}g\,\mathrm{d}\nu,
\end{multline*}
where, for the last identity, by using the orthonormality $\langle \Pi_{\alpha}\varphi,h_K^{\theta}\rangle = \alpha_K\langle\varphi\rangle_K$, we wrote 
\[
\sum_{I}c_I^2\frac{1_I}{|I|} = \sum_{K}\alpha_K^2\langle |f|\rangle_K^2\sum_{I^{(k)}=K}\frac{1_I}{|I|} = 2^{kd}\sum_{K}\alpha_K^2\langle |f|\rangle_K^2\frac{1_K}{|K|} = 2^{kd}\big(S_{\mathcal{D}}^{\theta}(\Pi_{\alpha}|f|)\big)^2,
\]
where 
$
\Pi_{\alpha}\varphi := \sum_{K}\alpha_K\langle \varphi\rangle_K h_K^{\theta}
$
is the dyadic paraproduct with symbol $\sum_K\alpha_Kh_K^{\theta}$, and $S_{\mathcal{D}}^{\theta}\varphi := (\sum_K|\langle\varphi,h_K^{\theta}\rangle|^2\frac{1_K}{|K|})^{1/2}$. Thus the second factor is precisely the square function that appears in \eqref{eq:TermGamma11}, but with $f$ replaced by $2^{kd/2}\Pi_{\alpha}|f|$. Continuing exactly as in \eqref{eq:TermGamma11}, that is, using $\nu = \nu^{1/r}\mu^{1/p}\lambda^{-1/q}$ and H\"older's inequality with $1=\frac{1}{r}+\frac{1}{p}+\frac{1}{q'}$, we obtain
\[
\int U_k^{\alpha}f\cdot g\leq 2^{kd/2}\|S_{\nu,\mathcal{D}}^{\eta}b\|_{L^r(\nu)}\|S_{\mathcal{D}}^{\theta}(\Pi_{\alpha}|f|)\|_{L^p(\mu)}\|M_{\mathcal{D}}g\|_{L^{q'}(\lambda^{1-q'})}.
\]
By the weighted bounds of the dyadic square and maximal functions ($\mu\in A_p$, $\lambda^{1-q'}\in A_{q'}$) and of paraproducts with BMO symbols (as recalled in the treatment of the term $B$; the symbol $\sum_K\alpha_Kh_K^{\theta}$ has dyadic BMO norm comparable to $\|\alpha\|_{\mathrm{Car}}$),
\begin{align*}
	\|S_{\mathcal{D}}^{\theta}(\Pi_{\alpha}|f|)\|_{L^p(\mu)}&\lesssim \|\Pi_{\alpha}|f|\|_{L^p(\mu)}\lesssim \|\alpha\|_{\mathrm{Car}}\|f\|_{L^p(\mu)}, \\
	\|M_{\mathcal{D}}g\|_{L^{q'}(\lambda^{1-q'})}&\lesssim\|g\|_{L^{q'}(\lambda^{1-q'})}.
\end{align*}
All the weighted bounds used are uniform over dyadic lattices. Taking the supremum over $g$ concludes the proof of the bound for $U_k^{\alpha}$.

For the particular term $A_2$ by using $\|\alpha\|_{\mathrm{Car}}\leq\|T1\|_{\mathrm{BMO}}$ we obtain \eqref{eq:A2bound}. The compactness of $A_2$ follows completely similarly as before, by approximating $b$ with $b_M$ as in the proof of Lemma \ref{lem:ParaProduct=Compact} and in the treatment of the term $B$.
\end{proof}

\subsection{Shifts}\label{sect:Shifts} 
Recall that
\begin{align*}
	R_1f &= \sum_{H} P_H^{(r+1)}TD_{H}^{(r,\mathrm{good})}f, \\  
	R_kf &= \sum_{|m|\sim 2^{k-2}}\sum_{H\,k\text{-good}}P_{H\dot + m}^{(r+1)}TD_{H}^{(r,\mathrm{good})}f,\quad k\geq 2.
\end{align*}
We prove that $\sum_{k\geq 1}[b,R_k]:L^p(\mu)\to L^q(\lambda)$ is bounded and compact, with a uniform bound over the dyadic lattice $\mathcal{D}$. We expand each individual shift commutator according to the following strategy from \cite{holmes_commutators_2017}.

\subsubsection*{Decomposition strategy}
We expand $[b,A] = bA-Ab$ as follows. Whenever a product $b\cdot h$ appears, apply \eqref{eq:product->Paraproduct}; this leads to 
\begin{equation}\label{eq:DecompStrategy}
    \begin{split}
        \left[b, A\right]  &=I_A + II_A + \mathcal{R}_A,\quad \text{where} \\
        I_Af &:=  \left(\Gamma_b + \Pi_b\right)A,\qquad 
        II_Af := A\left( \Gamma_b + \Pi_b \right),\qquad 
\mathcal{R}_Af := \Pi_{Af}b-A\Pi_fb.
    \end{split}
\end{equation}
 The terms $I_A,II_A$ will be handled with the following bounds
\begin{equation*}\label{eq:aid1}
\begin{split}
    \|(\Gamma_b+\Pi_b)\circ A\|_{L^{p}(\mu)\to L^{q}(\lambda)} 
    &\lesssim \|M^{\#}_{\nu,\mathcal{D}}b\|_{L^{r}(\nu)}\|A\|_{L^{p}(\mu)\to L^{p}(\mu)}, \\
    \|A\circ (\Gamma_b+\Pi_b)\|_{L^{p}(\mu)\to L^{q}(\lambda)} 
    &\lesssim \|M^{\#}_{\nu,\mathcal{D}}b\|_{L^{r}(\nu)}\|A\|_{L^{q}(\lambda)\to L^{q}(\lambda)},
    \end{split}
\end{equation*}
that follow immediately by Lemma \ref{lem:ParapProductBoundedness}.
Thus 
\begin{multline}\label{eq:DecompStratBounds}
    \|I_A\|_{L^{p}(\mu)\to L^{q}(\lambda)},\|II_A\|_{L^{p}(\mu)\to L^{q}(\lambda)}  \\ 
    \lesssim
\|M^{\#}_{\nu,\mathcal{D}}b\|_{L^{r}(\nu)}\left(\|A\|_{L^{p}(\mu)\to L^{p}(\mu)} + \|A\|_{L^{q}(\lambda)\to L^{q}(\lambda)}\right).
\end{multline}
If the right-hand side of \eqref{eq:DecompStratBounds} is bounded, boundedness and compactness of the terms $I_A, II_A$ follows immediately from Lemma \ref{lem:ParaProduct=Compact}.

Fix  $k\geq 1$. 
By the decomposition strategy \eqref{eq:DecompStrategy}, for each fixed $k\geq 1$, we write 
$$
[b,R_k] = I_{R_k}+II_{R_k}+\mathcal{R}_{R_k}.
$$ By the bounds \eqref{eq:DecompStratBounds} and Lemma \ref{lem:square} we have 
\begin{multline}\label{eq:ShiftProofSUMk1}
\|I_{R_k}\|_{L^p(\mu)\to L^q(\lambda)}+\|II_{R_k}\|_{L^p(\mu)\to L^q(\lambda)}\\\lesssim\sum_{\eta=1}^{2^d-1}\|S_{\nu,\mathcal{D}}^{\eta}b\|_{L^r(\nu)}\left(\|R_k\|_{L^p(\mu)\to L^p(\mu)}+\|R_k\|_{L^q(\lambda)\to L^q(\lambda)}\right),
\end{multline}
This bound will be summable in $k$, as we will later see.

Before bounding the remainder $\mathcal{R}_{R_k}f = R_k\Pi_f b - \Pi_{R_kf}b$ we arrange the shift $R_k$ into a nicer form.

\subsubsection*{Shift's size and orthogonality}
Let $K := H^{(k)}$ (which, for $k\geq 2$, is a common ancestor of $H$ and $H\dot+m$ for $k$-good $H$ and $|m|\sim 2^{k-2}$; while for $k=1$ the common ancestry is trivial). 
Write 
\[
R_k = \sum_{K\in\mathcal{D}}B_K,
\]
where 
\begin{align}\label{eq:ShiftsProof1}
B_Kf = \sum_{|m|\sim 2^{k-2}}\sum_{\substack{H\,k\text{-good}\\ H^{(k)}=K}}\ \sum_{I\subseteq H\dot+m\subseteq I^{(r)}}\ \sum_{\substack{J\,r\text{-good}\\ J^{(r)}=H}}D_ITD_Jf.
\end{align}
The kernel of the operator $B_K$ is 
\begin{align*}
b_K(x,y) = \sum_{|m|\sim 2^{k-2}}\sum_{\substack{H\,k\text{-good}\\ H^{(k)}=K}}\ \sum_{I\subseteq H\dot+m\subseteq I^{(r)}}\ \sum_{\substack{J\,r\text{-good}\\ J^{(r)}=H}}\ \sum_{\eta,\theta=1}^{2^d-1}\langle Th_J^{\theta},h_I^{\eta}\rangle h_I^{\eta}(x)h_J^{\theta}(y).
\end{align*}
The kernel satisfies the bound 
\begin{equation}\label{eq:ShiftKernel}
|b_K(x,y)|\lesssim \omega(2^{-k})\frac{1_K(x)1_K(y)}{|K|},
\end{equation}
where $C_0$ is independent of $k$, $K$ and $\mathcal{D}$.  Indeed, the bound \eqref{eq:ShiftKernel} follows from the smoothness estimate \eqref{eq:kernel:smoothness} of the Calder\'on--Zygmund kernel, see \cite[Lemmas 5.5 and 5.6]{herran_dyadic_2016}. (In \cite{herran_dyadic_2016} the factor $\omega(2^{-k})^{-1}$ is incorporated into the definition of $R_k$; with the normalisation of Theorem \ref{thm:ReprThmFigiel} the factor $\omega(2^{-k})$ appears in \eqref{eq:ShiftKernel}.)

For orthogonality, note that with $U_k := \{k,\dots,k+r\}$ and $V_k := \{k+r\}$ we have 
\begin{equation}\label{eq:ShiftStructure}
	B_K = D_K^{U_k}B_KD_K^{V_k},
\end{equation}
where
\begin{gather*}
	D_K^{U}f := \sum_{u\in U}D_K^{(u)},\qquad\text{where}\quad D_K^{(u)} = \sum_{I^{(u)}=K}D_I.
\end{gather*}
 We now start to denote $U := U_k$ and $V:=V_k$.
By  $B_K = B_KD_K^{V}$ and $B_K^* = B_K^*D_K^{U}$ and the kernel bound  \eqref{eq:ShiftKernel},  we have 
\begin{equation}\label{eq:BKpointwise}
	|B_Kf|\lesssim\omega(2^{-k})\langle |D_K^{V}f|\rangle_K1_K,\qquad |B_K^*g|\lesssim \omega(2^{-k})\langle |D_K^{U}g|\rangle_K1_K.
\end{equation}

\subsubsection*{Remainder decomposition} 
By \eqref{eq:ShiftStructure} write 
\begin{align}\label{eq:ShiftStructure2}
R_k = \sum_{K\in\mathcal{D}}B_K = \sum_{u\in U}\sum_{v\in V} \sum_{K\in\mathcal{D}}B_K^{u,v},\qquad B_K^{u,v} := D_K^{(u)}B_KD_K^{(v)}.
\end{align}
The remainder $\mathcal{R}_{A}f = \Pi_{Af}b-A\Pi_fb$ is linear in the variable $A$. Thus, by \eqref{eq:ShiftStructure2},
\begin{align*}
	\mathcal{R}_{R_k}f &=  \sum_{u\in U}\sum_{v\in V}\sum_{K\in\mathcal{D}}\mathcal{R}_{B_K^{u,v}}f, \\
	\mathcal{R}_{B_K^{u,v}}f &:= \Pi_{B_K^{u,v}f}b-B_K^{u,v}\Pi_fb.
\end{align*}
The finite $U,V$ summation is not used in the estimates anymore. Fix $u,v$ and denote 
\begin{align}\label{eq:ShiftRemainderStructure}
	\mathcal{R}^{u,v} = \sum_{K\in\mathcal{D}}\mathcal{R}_{B_K^{u,v}}.
\end{align}
The idea is to next exploit the difference on the level of the pieces of $B_K$ to add and subtract $\langle b\rangle_K.$
This can be done in the following estimate since for $I^{(u)} = J^{(v)} = K$ we have $D_I(B_K^{u,v}) = B_K^{u,v}D_J = B_K^{u,v}.$
Thus,
\begin{align*}
	\mathcal{R}_{B_K^{u,v}}f &= \sum_{I\in\mathcal{D}}D_I(B_K^{u,v}f)\langle b\rangle_I - B_K^{u,v}\Big(\sum_{J\in\mathcal{D}}D_Jf\,\langle b\rangle_J\Big)\\
	&= \sum_{I^{(u)}=K}D_I(B_K^{u,v}f)\langle b\rangle_I - B_K^{u,v}\Big(\sum_{J^{(v)}=K}D_Jf\,\langle b\rangle_J\Big)\\
	&= \sum_{I^{(u)}=K}D_I(B_K^{u,v}f)\big(\langle b\rangle_I-\langle b\rangle_K\big) - B_K^{u,v}\Big(\sum_{J^{(v)}=K}D_Jf\,\big(\langle b\rangle_J-\langle b\rangle_K\big)\Big)\\
	&:= \beta_K^{(u)}D_K^{(u)}B_K^{u,v}f - B_K^{u,v}\big(\beta_K^{(v)}D_K^{(v)}f\big),
\end{align*}
where 
\begin{equation}\label{eq:betaTelescope}
	\beta_K^{(u)} := \sum_{I^{(u)}=K}(\langle b\rangle_I-\langle b\rangle_K)1_I= \sum_{m=0}^{u-1}\sum_{L^{(m)}=K}D_Lb.
\end{equation}
Summing over $K$, we obtain
\begin{align}\label{eq:ShiftProof2}
	\mathcal{R}^{u,v}f = \sum_K\beta_K^{(u)}D_K^{(u)}B_K^{u,v}f -  \sum_KB_K^{u,v}\big(\beta_K^{(v)}D_K^{(v)}f\big) =:  \mathcal{R}^1f-\mathcal{R}^2f,
\end{align}
where cancellation between the terms $\mathcal{R}^1,\mathcal{R}^2$ will no longer be exploited. 

\subsubsection*{Terms $\mathcal{R}^1$ and $\mathcal{R}^2$.} We start with $\mathcal{R}^1$ and will bound the integral pairings $\langle \mathcal{R}^1f,g\rangle$ -- duality then concludes the proof. Since $\beta_K^{(u)}$ is constant on each $I$ with $I^{(u)}=K$, we have $\beta_K^{(u)}D_K^{(u)}\varphi = D_K^{(u)}(\beta_K^{(u)}\varphi)$ and thus, by \eqref{eq:betaTelescope},
\[
\langle \mathcal{R}^1f,g\rangle = \sum_K\sum_{m=0}^{u-1}\sum_{L^{(m)}=K}\langle B_K^{u,v}f, D_Lb\cdot D_K^{(u)}g\rangle.
\]
Since $m<u$, the function $D_Lb$ is constant on each $I$ with $I^{(u)}=K$, so $D_Lb\cdot D_K^{(u)}g$ lies in the range of $D_K^{(u)}$ and 
\begin{multline*}
\langle B_K^{u,v}f, D_Lb\cdot D_K^{(u)}g\rangle=\left\langle B_K(D_K^{(v)}f), D_K^{u}\left(D_Lb\cdot D_K^{(u)}\right)g\right\rangle \\ =\langle B_K(D_K^{(v)}f), D_Lb\cdot D_K^{(u)}g\rangle.
\end{multline*}
Hence, by \eqref{eq:BKpointwise}, also using that $D_K^V = D_K^{(v)}$, and by Lemma \ref{lem:HaarBasis},  we have 
\begin{align*}
|\langle B_K^{u,v}f, D_Lb\cdot D_K^{(u)}g\rangle|&\lesssim \omega(2^{-k})\langle|D_K^{(v)}f|\rangle_K\sum_{\eta}|\langle b,h_L^{\eta}\rangle||L|^{-1/2}\int_L|D_K^{(u)}g|\\
&\lesssim_r \omega(2^{-k})\langle|D_K^{(v)}f|\rangle_K\sum_{\eta}|\langle b,h_L^{\eta}\rangle||L|^{1/2}\langle S_{\mathcal{D}}g\rangle_L.
\end{align*}
Since $m<u\leq k+r$, we have 
\begin{multline}\label{eq:ShiftProof3}
|\langle \mathcal{R}^1f,g\rangle|\lesssim \omega(2^{-k})\sum_{\eta}\sum_{m=0}^{k+r-1}\sum_{L\in\mathcal{D}}|\langle b,h_L^{\eta}\rangle||L|^{1/2}\langle|D_{L^{(m)}}^{(v)}f|\rangle_{L^{(m)}}\langle S_{\mathcal{D}}g\rangle_L \\ =  \omega(2^{-k})\sum_{\eta}\sum_{m=0}^{k+r-1}\Sigma_{\eta,m}.
\end{multline}
Fix $\eta$ and $m$. We have,
\begin{multline*}
	\Sigma_{\eta,m}
	= \int \sum_{L\in\mathcal{D}}|\langle b,h_L^{\eta}\rangle| \frac{|L|^{1/2}}{\nu(L)}   \langle|D_{L^{(m)}}^{(v)}f|\rangle_{L^{(m)}}\langle S_{\mathcal{D}}g\rangle_L 1_L\,\mathrm{d}\nu \\
	\leq\int\Big(\sum_L|\langle b,h_L^{\eta}\rangle|^2\frac{|L|}{\nu(L)^2}1_L\Big)^{1/2}\Big(\sum_L\langle|D_{L^{(m)}}^{(v)}f|\rangle_{L^{(m)}}^21_L\Big)^{1/2}M_{\mathcal{D}}(S_{\mathcal{D}}g)\,\mathrm{d}\nu \\ 
	\leq \int S_{\nu,\mathcal{D}}^{\eta}b\cdot\Big(\sum_{K\in\mathcal{D}}\big(M_{\mathcal{D}}(D_K^{(v)}f)\big)^2\Big)^{1/2}\cdot M_{\mathcal{D}}(S_{\mathcal{D}}g)\,\mathrm{d}\nu,
\end{multline*}
where we used that $L^{(m)} = K$ on the last line. 
By $\nu=\nu^{1/r}\mu^{1/p}\lambda^{-1/q}$ and H\"older's inequality with $1=\frac{1}{r}+\frac{1}{p}+\frac{1}{q'}$ we have 
\begin{align*}
\Sigma_{\eta,m}&\leq\|S_{\nu,\mathcal{D}}^{\eta}b\|_{L^r(\nu)}\left\|\Big(\sum_{K\in\mathcal{D}}\big(M_{\mathcal{D}}(D_K^{(v)}f)\big)^2\Big)^{1/2}\right\|_{L^p(\mu)}\|M_{\mathcal{D}}(S_{\mathcal{D}}g)\|_{L^{q'}(\lambda^{1-q'})} \\
&\lesssim \|S_{\nu,\mathcal{D}}^{\eta}b\|_{L^r(\nu)}\|f\|_{L^p(\mu)}\|g\|_{L^{q'}(\lambda^{1-q'})},
\end{align*}
where we used the standard weighted square- and maximal function bounds and the vector-valued maximal inequality of Fefferman--Stein \cite{fefferman_maximal_1971,andersen_weighted_1981}:
\begin{align*} 
\left\|\Big(\sum_{K\in\mathcal{D}}\big(M_{\mathcal{D}}(D_K^{(v)}f)\big)^2\Big)^{1/2}\right\|_{L^p(\mu)} \lesssim \Big\|\Big(\sum_K|D_K^{(v)}f|^2\Big)^{1/2}\Big\|_{L^p(\mu)}=\|S_{\mathcal{D}}f\|_{L^p(\mu)}\lesssim\|f\|_{L^p(\mu)}.
\end{align*}
Alltogether, chaining the above bounds, we have 
\[
|\langle \mathcal{R}^1f,g\rangle|\lesssim(k+r)\,\omega(2^{-k})\sum_{\eta}\|S_{\nu,\mathcal{D}}^{\eta}b\|_{L^r(\nu)}\|f\|_{L^p(\mu)}\|g\|_{L^{q'}(\lambda^{1-q'})}.
\]
By duality this yields 
\[
\|\mathcal{R}^1\|_{L^{p}(\mu)\to L^{q}(\lambda)}  \lesssim_r\,\omega(2^{-k})\sum_{\eta}\|S_{\nu,\mathcal{D}}^{\eta}b\|_{L^r(\nu)}.
\]

The estimate for $\mathcal{R}^2$ is similar to that for $\mathcal{R}^1$; indeed, only using the second bound in \eqref{eq:BKpointwise} instead of the first everything is symmetric. Hence $\mathcal{R}^2$ satisfies the same bound as $\mathcal{R}^1$. Recalling \eqref{eq:ShiftProof2}, this yields 
\[
\|\mathcal{R}^{u,v}\|_{L^{p}(\mu)\to L^{q}(\lambda)}\lesssim(k+r)\,\omega(2^{-k})\sum_{\eta}\|S_{\nu,\mathcal{D}}^{\eta}b\|_{L^r(\nu)}.
\]
Thus, 
\begin{multline}\label{eq:ShiftProofSUMk2}
\|\mathcal{R}_{R_k}\|_{L^{p}(\mu)\to L^{q}(\lambda)} \leq \sum_{U}\sum_{V}\|\mathcal{R}^{u,v}\|_{L^{p}(\mu)\to L^{q}(\lambda)}  \\ \lesssim_r |U||V| \omega(2^{-k})k\sum_{\eta}\|S_{\nu,\mathcal{D}}^{\eta}b\|_{L^r(\nu)} \lesssim_r k\omega(2^{-k})\sum_{\eta}\|S_{\nu,\mathcal{D}}^{\eta}b\|_{L^r(\nu)}.
\end{multline}
\subsubsection*{Summation of the series}
Summing in $k$, using \eqref{eq:ShiftProofSUMk1} and \eqref{eq:ShiftProofSUMk2}, we find 
\begin{multline}\label{eq:ShiftProof5}
\|\sum_{k\geq 1}[b,R_k]\|_{L^{p}(\mu)\to L^{q}(\lambda)}\leq \sum_{k\geq 1}\|[b,R_k]\|_{L^{p}(\mu)\to L^{q}(\lambda)} \\ \lesssim \sum_{\eta}\|S_{\nu,\mathcal{D}}^{\eta}b\|_{L^r(\nu)}\left(\sum_{k\geq 1}k\omega(2^{-k}) + \|R_k\|_{L^p(\mu)\to L^p(\mu)}+\|R_k\|_{L^q(\lambda)\to L^q(\lambda)} \right) \\ \lesssim \sum_{\eta}\|S_{\nu,\mathcal{D}}^{\eta}b\|_{L^r(\nu)},
\end{multline}
where the last bound follows from Lemma \ref{lem:ShiftSeriesSums}  and the modified Dini condition \eqref{eq:DiniModified}. Indeed, since $\omega$ is doubling and non-decreasing, $k\,\omega(2^{-k})\lesssim\int_{2^{-k-1}}^{2^{-k}}\omega(t)\log\left(\frac{1}{t}\right)\frac{\mathrm{d}t}{t}$, and hence $\sum_{k\geq1}(k+r)\,\omega(2^{-k})<\infty$ by \eqref{eq:DiniModified}. This concludes the uniform boundedness of $\sum_{k\geq 1}[b,R_k]$ over all dyadic lattices. 

\subsubsection*{Compactness}
Then we verify compactness under the assumption $\sum_{\eta}\|S_{\nu,\mathcal{D}}^{\eta}b\|_{L^r(\nu)}<\infty$. The argument is completely similar to what we have already seen several times.
By \eqref{eq:ShiftProof5} the series converges and hence it is enough to show that each $[b,R_k]$ is compact -- then compactness follows by approximation. Since we already verified that $I_{R_k}, II_{R_k}$ are compact, it remains to show that $\mathcal{R}_{R_k}$ is compact.
Following \eqref{eq:ShiftStructure} through \eqref{eq:ShiftRemainderStructure}, it suffices to consider $\mathcal{R}^{u,v}=\mathcal{R}^1-\mathcal{R}^2$ for fixed $u\in U$ and $v\in V$. The operators $\mathcal{R}^1,\mathcal{R}^2$ are linear in $b$ and depend on $b$ only through the martingale differences $D_Lb$, see \eqref{eq:betaTelescope}. With $\mathcal{D}_M\uparrow\mathcal{D}$ finite and $b=b_M+h_M$, $h_M=\sum_{L\in\mathcal{D}\setminus\mathcal{D}_M}D_Lb$, as before, we have (paranthesizing the operator acting on the symbol $b$ instead of the function $f$),
\begin{multline*}
\|\mathcal{R}^{u,v}(b)-\mathcal{R}^{u,v}(b_M)\|_{L^p(\mu)\to L^q(\lambda)}  = \|\mathcal{R}^{u,v}(h_M)\|_{L^p(\mu)\to L^q(\lambda)} \\\lesssim(k+r)\,\omega(2^{-k})\sum_{\eta}\|S_{\nu,\mathcal{D}}^{\eta}h_M\|_{L^r(\nu)}\to 0,\quad\text{as}\quad M\to\infty,
\end{multline*}
by the dominated convergence argument of Lemma \ref{lem:ParaProduct=Compact}. Since $\mathcal{R}^{u,v}(b_M)$ are finite rank operators, hence compact, the operator $\mathcal{R}^{u,v}(b)$ is compact by being approximable by compact operators. 

This concludes the proof of Proposition \ref{prop:BloomCompSufficiency}.
\end{proof}
\section{Ai disclosure statement} 
All mathematical arguments in their final form were written and verified by the authors, who take full responsibility for all claims and arguments in the paper.

The idea to use the complete continuity characterisation of compact operators on reflexive Banach spaces was proposed by Claude, an AI model by Anthropic. Moreover,
within the proof of Proposition \ref{prop:BloomCompSufficiency}, Claude assisted in a part of it by writing a first version of Section \ref{sect:Shifts}.
\bibliographystyle{amsplain}
\bibliography{references}

\providecommand{\bysame}{\leavevmode\hbox to3em{\hrulefill}\thinspace}
\providecommand{\MR}{\relax\ifhmode\unskip\space\fi MR }
\providecommand{\MRhref}[2]{%
  \href{http://www.ams.org/mathscinet-getitem?mr=#1}{#2}
}
\providecommand{\href}[2]{#2}
\begin{thebibliography}{10}

\bibitem{andersen_weighted_1981}
K.~F. Andersen and R.~T. John, \emph{Weighted inequalities for vector-valued
  maximal functions and singular integrals}, Stud. Math. \textbf{69} (1981),
  19--31.

\bibitem{bloom_commutator_1985}
S.~Bloom, \emph{A commutator theorem and weighted {BMO}}, Trans. Am. Math. Soc.
  \textbf{292} (1985), no.~1, 103--122.

\bibitem{coifman_factorization_1976}
R.~R. Coifman, R.~Rochberg, and G.~Weiss, \emph{Factorization theorems for
  {Hardy} spaces in several variables}, Ann. Math. (2) \textbf{103} (1976),
  no.~3, 611--635.

\bibitem{di_plinio_multilinear_2020}
F.~Di~Plinio, K.~Li, H.~Martikainen, and E.~Vuorinen, \emph{Multilinear
  operator-valued {Calderón}-{Zygmund} theory}, J. Funct. Anal. \textbf{279}
  (2020), no.~8, 108666.

\bibitem{di_plinio_multilinear_2020-1}
\bysame, \emph{Multilinear singular integrals on non-commutative {$L^p$}
  spaces}, Math. Ann. (2020).

\bibitem{fefferman_maximal_1971}
C.~Fefferman and E.~M. Stein, \emph{Some maximal inequalities}, Am. J. Math.
  \textbf{93} (1971), 107--115.

\bibitem{fefferman_hp_1972}
\bysame, \emph{H$^{\textrm{p}}$ spaces of several variables}, Acta Math.
  \textbf{129} (1972), no.~3-4, 137--193.

\bibitem{guo_boundedness_2021}
W.~Guo, J.~He, H.~Wu, and D.~Yang, \emph{Boundedness and compactness of
  commutators associated with {Lipshitz} functions}, Anal. Appl. \textbf{20}
  (2021), no.~1, 1--37.

\bibitem{gutierrez_weakly_1993}
Joaquín~M. Gutiérrez, \emph{Weakly continuous functions on {Banach} spaces
  not containing {$\ell_1$}}, Proc. Am. Math. Soc. \textbf{119} (1993), no.~1,
  147--152.

\bibitem{herran_dyadic_2016}
Ana Grau de~la Herrán and Tuomas~P. Hytonen, \emph{Dyadic {Representation} and
  {Boundedness} of {Nonhomogeneous} {Calderón}-{Zygmund} {Operators} with
  {Mild} {Kernel} {Regularity}}, Mich. Math. J. (2016).

\bibitem{holmes_commutators_2017}
I.~Holmes, M.~T. Lacey, and B.~D. Wick, \emph{Commutators in the two-weight
  setting}, Math. Ann. \textbf{367} (2017), no.~1-2, 51--80.

\bibitem{holmes_blooms_2016}
Irina Holmes, Michael~T. Lacey, and Brett~D. Wick, \emph{Bloom's inequality:
  commutators in a two-weight setting}, Arch. Math. \textbf{106} (2016), no.~1,
  53--63.

\bibitem{hytonen_lp--lq_2023}
T.~Hytönen, K.~Li, J.~Tao, and D.~Yang, \emph{The {$L^p$}-to-{$L^q$}
  compactness of commutators with {$p>q$}}, Stud. Math. \textbf{271} (2023),
  no.~1, 85--105.

\bibitem{hytonen_fractional_2023}
T.~Hytönen, T.~Oikari, and J.~Sinko, \emph{Fractional {Bloom} boundedness and
  compactness of commutators}, Forum Math. \textbf{35} (2023), no.~3.

\bibitem{hytonen_sharp_2012}
T.~P. Hytönen, \emph{The sharp weighted bound for general
  {Calderón}-{Zygmund} operators}, Ann. Math. (2) \textbf{175} (2012), no.~3,
  1473--1506.

\bibitem{hytonen_lp--lq_2021}
Tuomas~P. Hytönen, \emph{The {$L^p$}-to-{$L^q$} boundedness of commutators
  with applications to the {Jacobian} operator}, J. Math. Pures Appl.
  \textbf{156} (2021), 351--391.

\bibitem{hanninen_operator-valued_2016}
T.~S. Hänninen and T.~P. Hytönen, \emph{Operator-valued dyadic shifts and the
  {T}(1) theorem}, Monatsh. Math. \textbf{180} (2016), no.~2, 213--253.

\bibitem{hanninen_weighted_2025}
Timo~S. Hänninen, Emiel Lorist, and Jaakko Sinko, \emph{Weighted {$L^p\to
  L^q$}-boundedness of commutators and paraproducts in the {Bloom} setting}, J.
  Math. Pures Appl. \textbf{203} (2025), 103772.

\bibitem{janson_mean_1978}
S.~Janson, \emph{Mean oscillation and commutators of singular integral
  operators}, Ark. Mat. \textbf{16} (1978), no.~2, 263--270.

\bibitem{lacey_compactness_2022}
Michael Lacey and Ji~Li, \emph{Compactness of commutator of {Riesz} transforms
  in the two weight setting}, J. Math. Anal. Appl. \textbf{508} (2022), no.~1,
  Paper No. 125869, 11. \MR{4345997}

\bibitem{li_bilinear_2019}
K.~Li, H.~Martikainen, Y.~Ou, and E.~Vuorinen, \emph{Bilinear representation
  theorem}, Trans. Am. Math. Soc. \textbf{371} (2019), no.~6, 4193--4214.

\bibitem{martikainen_representation_2012}
H.~Martikainen, \emph{Representation of bi-parameter singular integrals by
  dyadic operators}, Adv. Math. \textbf{229} (2012), no.~3, 1734--1761.

\bibitem{meyers_mean_1964}
N.~G. Meyers, \emph{Mean {Oscillation} {Over} {Cubes} and {Hölder}
  {Continuity}}, Proc. Am. Math. Soc. \textbf{15} (1964), no.~5, 717--721.

\bibitem{nehari_bounded_1957}
Z.~Nehari, \emph{On bounded bilinear forms}, Ann. Math. \textbf{65} (1957),
  153--162.

\bibitem{oikari_note_2025}
Tuomas Oikari, \emph{Note on the compactness of commutators}, Proc. Am. Math.
  Soc. (2025).

\bibitem{ou_multi-parameter_2017}
Y.~Ou, \emph{Multi-parameter singular integral operators and representation
  theorem}, Rev. Mat. Iberoam. \textbf{33} (2017), no.~1, 325--350.

\bibitem{petermichl_dyadic_2000}
S.~Petermichl, \emph{Dyadic shifts and a logarithmic estimate for {Hankel}
  operators with matrix symbol}, C. R. Acad. Sci., Sér. I, Math. \textbf{330}
  (2000), no.~6, 455--460.

\end{thebibliography}

\end{document}